\documentclass[11pt,a4paper]{article}
\usepackage[a4paper,left=22mm,right=22mm,top=19mm,bottom=21mm]{geometry}
\usepackage[T1]{fontenc}
\usepackage{amsmath,amssymb,mathpazo,microtype,xcolor}
\usepackage[hidelinks]{hyperref}
\definecolor{sea}{RGB}{0,93,99}
\newcommand{\topic}[1]{\par\medskip\noindent\textcolor{sea}{\textbf{#1}}\enspace}
\newcommand{\heading}[1]{{\Large\color{sea}\bfseries #1\par}\smallskip}
\newcommand{\en}{\mathcal E}
\newcommand{\E}{\mathbb E}
\newcommand{\Prob}{\mathbb P}
\newcommand{\HH}{\mathbb H}
\newcommand{\ZZ}{\mathbb Z}
\newcommand{\fin}{\hfill$\square$}
\hypersetup{pdftitle={A spectral criterion for recurrence of local limits},pdfauthor={Itai Benjamini}}
\begin{document}
\begin{center}
{\LARGE A spectral criterion for recurrence of local limits\par}
\medskip Itai Benjamini
\end{center}
\begin{abstract}
If every connected induced subgraph on $m\ge2$ vertices of a bounded-degree infinite graph satisfies $m\lambda_2\le A(1+\log m)$, every local (BS) limit of its finite connected subgraphs is almost surely recurrent. The cutoffs used in the proof also give the planar recurrence theorem of Gurel-Gurevich and Nachmias. On a finite connected simple graph of order $n$, the stronger bound $m\lambda_2\le A$ on all such subgraphs implies $\lambda_j\le CAj/n$ for $2\le j\le n$. The higher eigenvalue estimates give cover-time lower bounds of order $n(\log n)^2$ for bounded-degree planar graphs and $n\log n\,\log\log n$ for finite connected subgraphs of a cocompact lattice in $\HH^3$, valid from every starting vertex.
\end{abstract}

Can a transient graph have only recurrent local limits of its finite connected subgraphs? In $\ZZ^3$, a vertex chosen uniformly in a large box is usually far from the boundary. The boxes converge locally to $\ZZ^3$ itself, and the limit is transient. For a cocompact lattice in hyperbolic three-space, every such limit is almost surely recurrent, however the finite subgraphs are chosen. We give a spectral criterion for this phenomenon.

\smallskip
Given a finite connected graph $F_n$, possibly random, choose $o_n$ uniformly from $V(F_n)$. Write $B_r(F,x)$ for the subgraph induced by the vertices at distance at most $r$ from $x$ in $F$, rooted at $x$. A random connected, locally finite rooted graph $(G,o)$ is the \emph{Benjamini--Schramm (BS) limit} of $(F_n)$ if, for every integer $r\ge0$ and every finite rooted graph $H$,
\[
\Prob\{B_r(F_n,o_n)\simeq H\}\longrightarrow\Prob\{B_r(G,o)\simeq H\}.
\]
Here $\simeq$ means rooted isomorphism. For deterministic $F_n$, the left side is the fraction of vertices with rooted $r$-ball $H$. The limit is \emph{almost surely recurrent} if, for almost every $(G,o)$, simple random walk started at $o$ returns to $o$ infinitely often with probability one.

A \emph{piece} of an infinite connected graph $X$ is any finite connected subgraph. A piece may omit edges, and a sequence of pieces need not exhaust $X$. We call $X$ \emph{universally recurrent} if every subsequential BS limit of every sequence of its pieces is almost surely recurrent.

For a finite connected graph $Q$ of order $m\ge2$, let $0=\lambda_1(Q)<\lambda_2(Q)\le\cdots\le\lambda_m(Q)$ be the eigenvalues of its combinatorial Laplacian $L_Q$ (degree minus adjacency). Then $m\lambda_2(Q)$ is the least energy $\en_Q(f)=\sum_{xy\in E(Q)}(f(x)-f(y))^2$ among functions of variance one under the uniform law.

\smallskip
\textbf{Theorem 1 (Recurrence).} \emph{Let $(F_n)$ be a sequence of finite connected graphs of uniformly bounded degree. Suppose that every connected induced subgraph $Q$ of any $F_n$, of order $m\ge2$, satisfies}
\[
m\lambda_2(Q)\le A(1+\log m)
\]
\emph{for a fixed $A>0$. Then every subsequential BS limit of $(F_n)$ is almost surely recurrent.}

In particular, a bounded-degree infinite graph $X$ is universally recurrent if this bound holds on its induced pieces. Indeed, deleting edges on a fixed vertex set can only decrease $\lambda_2$.

With a constant bound on $m\lambda_2$, one small eigenvalue on each piece controls the whole spectrum.

\textbf{Theorem 2 (Higher eigenvalues).} \emph{Let $F$ be a finite connected simple graph on $n\ge2$ vertices. If $m\lambda_2(Q)\le A$ on every connected induced subgraph $Q$ of order $m\ge2$, then}
\[
\lambda_j(F)\le C A\,j/n\qquad (2\le j\le n),
\]
\emph{where $C$ is absolute.}

We first show how cutoffs of small support and energy force returns at a uniform root, then construct them from a second eigenfunction. In the planar case we remove high-degree vertices and count the edges lost. We also use the cutoffs to count low eigenvalues. This gives Theorem~2 and cover-time bounds in the plane and in hyperbolic three-space.

\newpage
\heading{From cutoffs to returns and eigenvalues}\phantomsection\label{pg:returns}

We use the cutoff lemma to prove recurrence by integrating a return bound at the root. A second use of the same estimate counts low eigenvalues.

\textbf{Cutoff lemma.} \emph{Fix $A>0$ and let $h(m)=\log(em)$ or $h(m)=1$. Suppose that every connected induced subgraph $Q$ of a finite connected graph $F$ satisfies $|Q|\lambda_2(Q)\le Ah(|Q|)$ when $|Q|\ge2$. For each integer $k\ge1$ there is a finite family of functions $u_i:F\to[0,1]$, each supported on at most $k$ vertices, such that}
\begin{equation}
\sum_i u_i(x)^2=1\quad(x\in F),\qquad
\sum_i\en_F(u_i)\le C A |F|\,h(k)/k. \tag{1}
\end{equation}
\emph{Here and below $C$ denotes an absolute constant.} We prove the lemma on the next page.

\topic{Two walks from the same vertex.}
Let $K(x,y)=p_t(x,y)$ denote the kernel of $K=e^{-tL_F}$, the walk jumping at rate one along each edge. Two independent walks from $x$ coincide at time $t$ with probability $\sum_y K(x,y)^2=p_{2t}(x,x)$, by symmetry.

A function of small energy changes little under the walk. Indeed $(1-e^{-t\lambda})^2\le t\lambda$, so expanding in eigenfunctions gives
\[
\sum_{x,i}|u_i(x)-(Ku_i)(x)|^2\le t\sum_i\en_F(u_i)\le C A |F|\,t\,h(k)/k .
\]
Take $h(k)=\log(ek)$. Given $0<\varepsilon<1$ and $t\ge2$, choose $k=\lceil Bt\log(et)\rceil$. Since $t\log(ek)/k\le C(1+\log B)/B$ for $B\ge1$, taking $B=B(A,\varepsilon)$ large makes the right side at most $\varepsilon |F|/4$. Thus at all but an $\varepsilon$ fraction of the vertices, $((Ku_i)(x))_i$ is within $1/2$ of the unit vector $(u_i(x))_i$. For each such $x$, Cauchy--Schwarz on the support of each $u_i$ gives
\[
\tfrac14\le \sum_i |(Ku_i)(x)|^2
\le k\sum_y K(x,y)^2\sum_i u_i(y)^2
= k p_{2t}(x,x).
\]
We have proved that at a uniform root $o$, for every $t\ge2$,
\begin{equation}
\Prob\!\left\{p_{2t}(o,o)\ge \frac{c(A,\varepsilon)}{t\log(et)}\right\}\ge 1-\varepsilon . \tag{2}
\end{equation}

\topic{Passing to a local limit.}
At fixed $t$, approximate the kernel using a rate-$\Delta$ clock, where $\Delta\ge1$ bounds the degrees. At each ring choose each neighbour with probability $1/\Delta$ and otherwise stay put. The rooted $R$-ball suffices for the first $R$ rings, and $\Prob\{\mathrm{Poisson}(2t\Delta)>R\}\to0$. Hence $p_{2t}(o,o)$ is continuous and (2) passes to the limit by closedness.

\topic{Almost-sure recurrence.}
The exceptional roots may depend on time. Write $J(o)=\int_0^\infty p_s(o,o)\,ds$ for the expected occupation time. It is finite precisely in the transient case, since the jump chain is simple random walk. If transience had positive probability, $B=\{J(o)\le M\}$ would have probability $q>0$ for some finite $M$. With $\varepsilon=q/2$, the event in (2) meets $B$ with probability at least $q/2$ at each $t$. This gives the contradiction
\[
\tfrac12 Mq\ \ge\ \int_2^\infty \E[\mathbf 1_B p_{2t}(o,o)]\,dt
\ \ge\ \frac{q\,c(A,q/2)}2\int_2^\infty\frac{dt}{t\log(et)}=\infty .
\]

\topic{Counting low eigenvalues.}
The same support estimate will also prove Theorem~2. Put $n=|F|$ and project by $P$ onto eigenvalues at most $\theta=2CAh(k)/k$, with $C$ from (1). At least half the total squared norm $n$ survives, since $\sum_i\|(I-P)u_i\|_2^2\le\theta^{-1}\sum_i\en_F(u_i)\le n/2$. For each unit vector $e$, Cauchy--Schwarz on the supports gives
\[
\sum_i|\langle u_i,e\rangle|^2\le k\sum_y |e(y)|^2\sum_i u_i(y)^2=k.
\]
Summing over an orthonormal basis of the range of $P$ gives $\mathrm{rank}(P)\ge n/(2k)$.

\newpage
\heading{Building the cutoffs}

We prove the cutoff lemma by doubling the size of the pieces. A drop of one on a path costs one unit of energy across a single edge, but only $1/L$ when spread evenly over $L$ edges. Two overlapping pieces give their cutoffs room to taper. One piece has at most half the vertices. Its better energy bound pays for the overlap when we average over the level of the cut.

\topic{Doubling the size.}
We track the square root of the energy per vertex at each doubling. Fix the support bound $k$ and let $m\ge k$. Suppose that on each connected induced piece $P$ of size at most $m$ we can build cutoffs whose squares sum to one and whose total energy is at most $a^2|P|$, with $a\ge0$. We claim that up to size $2m$ the same holds with $a$ replaced by
\[
b=a+K\sqrt{\Lambda},\qquad \Lambda=A h(2m)/m,
\]
where $K$ is an absolute constant. For $m<|Q|\le2m$, induct on $|Q|$, so the bound with $b$ is already available on each proper connected induced subgraph of $Q$.

\topic{What the overlap costs.}
To split $Q$, choose the sign of a second eigenfunction $\phi$ so that at most half the vertices have $\phi>0$, and scale it to have $\max\phi=1$. For $0<t<1$ and $0<\delta\le1/4$, let $g$ rise linearly from zero to one as $\phi$ goes from $(1-\delta)t$ to $t$, and stay constant on either side. The two sides $S=\{g>0\}$ and $R=\{g<1\}$ are proper and cover $Q$. Since $|S|\le m$, cutoffs on the components of $S$ cost at most $a^2|S|$ altogether. Those on the components of $R$ cost at most $b^2|R|$.

Multiply the two families by $\sin(\pi g/2)$ and $\cos(\pi g/2)$ respectively and extend by zero. Supports only shrink, and the squares still sum to one. Within a side the identity $\|pu-qv\|^2=(p-q)^2+pq\|u-v\|^2$ for unit vectors shows that the extra cost on an edge is at most the squared change in its weight. On an edge leaving that side the cost is exactly the squared change, since the outside weight is zero. The pair of weights is $\pi/2$-Lipschitz in $g$, so the total extra cost is at most $(\pi/2)^2\en_Q(g)$. As $|S|+|R|=|Q|+|S\cap R|$, it suffices to show
\begin{equation}
b^2|S\cap R|+(\pi/2)^2\en_Q(g)\le (b^2-a^2)|S|. \tag{3}
\end{equation}

\topic{Choosing the level.}
Choose $t^2$ uniformly on $(0,1)$. A vertex of height $z_x=\max(\phi(x),0)$ then lies above the upper level with probability $z_x^2$. Its probability of lying in $S$ is $\min(1,z_x^2/(1-\delta)^2)$. Summing over $x$ gives
\[
(1-\delta)^2\E|S|\le\E|S\setminus R|=\sum_x z_x^2\le\E|S|,
\qquad \E|S\cap R|\le2\delta\E|S|.
\]

On each edge, write $\nabla g$ and $\nabla\phi$ for the endpoint differences in the same order. By the slope of the ramp, $(\nabla g)^2\le(\nabla g)(\nabla\phi)/(\delta t)$. Summing and using the eigenvalue equation gives $\en_Q(g)\le \lambda_2(Q)\sum_x z_x g(x)/(\delta t)$. The density $2t$ cancels $1/t$ in the average. Using $\lambda_2(Q)\le\Lambda$ and $0\le g(x)\le\mathbf1_{\{t<z_x/(1-\delta)\}}$, we obtain
\[
\E\en_Q(g)\le\frac{2\Lambda}{\delta}\sum_x z_x\min\!\left(1,\frac{z_x}{1-\delta}\right)
\le \frac{2\Lambda}{\delta(1-\delta)}\,\E|S|.
\]

The expected left side of (3) is at most $(2b^2\delta+C\Lambda/\delta)\E|S|$. Take $\delta=\sqrt{\Lambda}/b\le1/K$. For large enough $K$ the coefficient is at most $b(b-a)\le b^2-a^2$. Hence (3) holds for some $t$, completing the induction.

\topic{Summing over sizes.}
At size $k$ the constant cutoff one gives $a=0$. Summing the increases over all doublings gives
\[
a\le K\sum_{j\ge0}\sqrt{\frac{A h(2^{j+1}k)}{2^j k}}
\le C\sqrt{\frac{A h(k)}{k}},
\]
since $h(2^{j+1}k)\le(j+2)h(k)$ and $\sum_{j\ge0}\sqrt{(j+2)/2^j}<\infty$. Squaring proves (1).\fin

\newpage
\heading{Two applications of the recurrence criterion}

For planar graphs we remove vertices of large degree and count the edges across the cut. For a lattice in hyperbolic three-space the required gap estimate is already known.

\textbf{Theorem (Gurel-Gurevich and Nachmias \cite{ggn}).} \emph{Let $(G,o)$ be a local limit of finite planar graphs. If $d=\deg_G(o)$ satisfies $\Prob(d>D)\le a e^{-bD}$ for some $a,b>0$ and all $D\ge1$, then $G$ is almost surely recurrent.}

This extends the bounded-degree theorem of the author and Schramm \cite{bs} and implies recurrence of the uniform infinite planar triangulation and quadrangulation \cite{ggn}. Lee gave a more general proof for graphs excluding a fixed minor, using conformal metrics to construct disjoint capacitors \cite{lee}.

\topic{Cutting at degree $D$.}
Let $H$ be the subgraph of a finite planar graph $F$ induced by its vertices of degree at most $D$. On every connected induced piece $Q$ of $H$ with $|Q|\ge2$, Spielman and Teng give $|Q|\lambda_2(Q)\le8D$ \cite{st}. This also holds for parallel edges. In their packing of the underlying simple graph, each squared cap radius enters the energy bound at most $D$ times when edges are counted with multiplicity. Apply (1) with $h=1$ on each component of $H$ and extend the cutoffs by zero. Each edge leaving $H$ contributes exactly one to the total energy, since $\sum_i u_i(x)^2=1$ at its endpoint $x\in H$. Thus
\[
\sum_i\en_F(u_i)\le CD|H|/k+|\partial_E H|.
\]

Let $q_s^D$ be the kernel of the walk killed on leaving $H$, set to zero for a root outside $H$. Its Dirichlet energy is the energy in $F$ of the zero extension, and symmetry gives $q_{2t}^D(x,x)=\sum_{y\in H}q_t^D(x,y)^2$. Thus the two-walk argument on page~\pageref{pg:returns} bounds the fraction of all vertices lying in $H$ with $q_{2t}^D(x,x)<1/(4k)$ by $4t\sum_i\en_F(u_i)/|F|$.

\topic{Passing to the limit.}
For fixed $D$ the killed walk has rate at most $D$. Up to $R$ rings of its Poisson clock, the rooted $(R+1)$-ball suffices. Its kernel is therefore continuous in the rooted graph, and the strict sublevel event above is open. The boundary count at the low-degree endpoint is a bounded function of the rooted two-ball, so its mean passes to the limit as well. To bound this mean, first count only edges whose other endpoint has degree at most $M$. Counting from either end gives the same mean in each finite graph. Both counts are now bounded, so the limiting mean is at most $\E[d\,\mathbf1_{\{D<d\le M\}}]$. Let $M\uparrow\infty$.

On the limit graph use the full walk stopped at explosion, with return kernel $p_s$. It dominates each killed kernel. Passing the finite bound to the limit gives
\[
\Prob\!\left(p_{2t}(o,o)<\frac1{4k}\right)
\le \Prob(d>D)+4t\left(\frac{CD}{k}+\E[d\,\mathbf1_{\{d>D\}}]\right).
\]

For large $t$, take $D=\lceil K\log t\rceil$. The exponential tail gives $t\E[d\,\mathbf1_{\{d>D\}}]\to0$ for large enough $K$. Given $\varepsilon>0$, take $k=\lceil B_\varepsilon tD\rceil$ with $B_\varepsilon$ large. The last display gives $p_{2t}(o,o)\ge c_\varepsilon/(t\log t)$ with probability at least $1-\varepsilon$ for all sufficiently large $t$. On a transient graph the expected occupation time at $o$ is finite, since each visit lasts $1/d$ in expectation. Integrating as on page~\pageref{pg:returns} gives the same contradiction.\fin

For degree-biased roots, reweight the rooted law by $1/\max(d,1)$ and normalize. This makes the finite root uniform given its graph. The bounded positive weight passes to the limit, preserving the exponential tail and the almost-sure conclusion.

For a finite connected simple planar graph, the same Spielman--Teng estimate and Theorem~2 give $\lambda_j(F)\le C\Delta j/n$, where $n=|F|$ and $\Delta$ is its maximum degree. This is the planar higher-eigenvalue bound of Kelner, Lee, Price and Teng \cite{klpt}.

\topic{Hyperbolic three-space.}
Let $X$ be a Cayley graph of a cocompact lattice in $\HH^3$. Hume, Mackay and Tessera give $m\lambda_2(Q)\le C_X\log(em)$ on every induced piece of order $m\ge2$ \cite[Theorem 13.3 in the preprint]{hmt}. Thus $X$ is universally recurrent by Theorem~1, although $X$ is transient. The dyadic model also admits a direct proof \cite{dyadic}.

\newpage
\heading{Higher eigenvalues and cover times}

We use the eigenvalue count to bound resistance and then cover time from every start.

\topic{The higher eigenvalues.}
At least $n/(2k)$ eigenvalues are at most $2CAh(k)/k$ by the projection estimate on page~\pageref{pg:returns}. For $2\le j\le n/2$ take $k=\lfloor n/(2j)\rfloor\ge n/(4j)$ to get
\begin{equation}
\lambda_j(F)\le C A\,\frac{j}{n}\,h(n/j). \tag{4}
\end{equation}
For $h=1$, the closed neighbourhood of a vertex of maximum degree $d$ contains a spanning star, so $\lambda_2\ge1$ there and $d+1\le A$. Thus $\lambda_j(F)\le2d\le4Aj/n$ for $j>n/2$, proving Theorem~2. On pieces of $X$, (4) gives $\lambda_j\le C_X(j/n)\log(en/j)$, also valid for $j>n/2$ by bounded degree.

\topic{Cover times.}
Let $T_x(F)$ be the expected number of steps for simple random walk from $x$ to visit every vertex. The same spectral estimate (4) yields, for every start and all large $n$,
\[
T_x(F)\ge (c/\Delta)n(\log n)^2\quad\text{for planar }F,\qquad
T_x(F)\ge c_X n\log n\,\log\log n\quad\text{for }F\subset X.
\]
For bounded degree, this recovers the planar cover-time lower bound of Jonasson and Schramm \cite{js}.

Ground a set $W$ of $q$ vertices, $1\le q\le s:=\lfloor n^{3/4}\rfloor$. Deleting their rows and columns from $L_F$ gives the grounded Laplacian $L_D$. A unit current from $v\notin W$ to ground gives a voltage $f$ satisfying $L_D f=\mathbf 1_v$, so the effective resistance is $R(v,W)=f(v)=(L_D^{-1})_{vv}$. Since $F$ is connected, $L_D$ is positive definite. Its eigenvalues in increasing order satisfy $\mu_i\le\lambda_{i+q}(F)$ by interlacing. Taking the trace gives
\[
\sum_{v\notin W} R(v,W)=\sum_{i=1}^{n-q}\frac1{\mu_i}
\ge \sum_{j=q+1}^n\frac1{\lambda_j(F)}
\ge nr,\qquad r:=\frac1n\sum_{j>s}\frac1{\lambda_j(F)}.
\]
By averaging, some $v\notin W$ has $R(v,W)\ge r$. Since grounding all of $W$ only decreases resistance, $R(v,w)\ge r$ for each $w\in W$. Start with one vertex and repeat to obtain a set $S$ of $s$ vertices at pairwise resistance at least $r$.

\topic{Why every start works.}
Fix $x$. Write $M=|E(F)|$ and $H(u,v)$ for the mean hitting time. Tetali's formula \cite[(2.4)]{js} gives
\[
H(u,v)=MR(u,v)+g(v)-g(u),\qquad g(v)=\tfrac12\sum_z d(z)R(v,z).
\]
Here $d$ denotes degree. Sum against $d(v)$, using $H(x,v)\le T_x(F)$. The terms involving $g(x)$ cancel, giving $\sum_v g(v)\le\sum_v d(v)g(v)\le 2MT_x(F)$. We may assume $T_x(F)<nr\log n$. Then at least half of $S$ has $g\le4Mnr\log n/s$. Divide this range into intervals of width $Mr/2$. One interval contains at least $c s^2/(n\log n)\ge n^{1/3}$ vertices for large $n$. Between any two of them both hitting times are at least $Mr/2$. Matthews' bound \cite[Lemma~2.1]{js} now gives $T_x(F)\ge cMr\log n\ge c' nr\log n$. For $s<j\le n/2$, (4) gives $1/(n\lambda_j)\ge c/(\Delta j)$ in the plane and $1/(n\lambda_j)\ge c_X/[j\log(en/j)]$ in $X$. Summing gives $r\ge(c/\Delta)\log n$ and $r\ge c_X\log\log n$, respectively.

{\footnotesize\medskip\emph{Acknowledgment.} ChatGPT was central in developing and checking the arguments and in writing the paper. Needless to say, the chat takes full responsibility for the text.\par}
\begingroup\footnotesize
\makeatletter\renewcommand\section{\@startsection{section}{1}{0pt}{5pt}{2pt}{\normalsize\bfseries}}\makeatother
\endgroup

\begin{thebibliography}{9}\setlength{\itemsep}{0pt}\setlength{\parskip}{0pt}
\bibitem{dyadic} I. Benjamini, \emph{Recurrence of local limits in hyperbolic three-space}, manuscript, 2026.
\bibitem{bs} I. Benjamini and O. Schramm, Recurrence of distributional limits of finite planar graphs, \emph{Electron. J. Probab.} 6 (2001), paper 23.
\bibitem{ggn} O. Gurel-Gurevich and A. Nachmias, \href{https://doi.org/10.4007/annals.2013.177.2.10}{Recurrence of planar graph limits}, \emph{Ann. of Math.} 177 (2013), 761--781.
\bibitem{hmt} D. Hume, J. M. Mackay and R. Tessera, \href{https://arxiv.org/abs/1707.02151}{Poincar\'e profiles of groups and spaces}, \emph{Rev. Mat. Iberoam.} 36 (2020), 1835--1886.
\bibitem{js} J. Jonasson and O. Schramm, \href{https://doi.org/10.1214/ECP.v5-1022}{On the cover time of planar graphs}, \emph{Electron. Commun. Probab.} 5 (2000), 85--90.
\bibitem{klpt} J. A. Kelner, J. R. Lee, G. N. Price and S.-H. Teng, Metric uniformization and spectral bounds for graphs, \emph{Geom. Funct. Anal.} 21 (2011), 1117--1143.
\bibitem{lee} J. R. Lee, \href{https://arxiv.org/abs/1701.01598}{Conformal growth rates and spectral geometry on distributional limits of graphs}, \emph{Ann. Probab.} 49 (2021), 2671--2731.
\bibitem{st} D. A. Spielman and S.-H. Teng, Spectral partitioning works: planar graphs and finite element meshes, \emph{Linear Algebra Appl.} 421 (2007), 284--305.
\end{thebibliography}
\end{document}